\documentclass{amsart}
\usepackage{algorithm}
\usepackage{algorithmic}
\usepackage{amsmath,amsthm}
\usepackage{verbatim}
\usepackage{marvosym}
\usepackage{graphicx}
\usepackage{color}
\usepackage{epsfig}
\usepackage{rotating}
\usepackage{lscape}
\usepackage{bm}
\usepackage{mathrsfs, euscript, mathdesign}
\usepackage[normalem]{ulem}
\usepackage{cleveref}
\usepackage{baskervald}
\usepackage[T1]{fontenc}

\usepackage{tikz}
\usetikzlibrary{cd}
\usepackage{thmtools}
\usepackage{thm-restate}

\usepackage{amssymb}

\theoremstyle{plain}
\newtheorem{theorem}{Theorem}[section]

\newtheorem{prop}[theorem]{Proposition}
\newtheorem{lemma}[theorem]{Lemma}
\newtheorem{claim}[theorem]{Claim}

\theoremstyle{definition}
\newtheorem{definition}[theorem]{Definition}
\newtheorem{remark}[theorem]{Remark}

{\kern -4pt}

\makeatletter
\newcommand*{\house}[1]{%
\mathord{%
\mathpalette\@house{#1}%
}%
}
\newcommand*{\@house}[2]{%
\dimen@=\fontdimen8 %
\ifx#1\scriptscriptstyle\scriptscriptfont
\else\ifx#1\scriptstyle\scriptfont
\else\textfont\fi\fi
3 %
\sbox0{%
$#1%
\vrule width\dimen@\relax
\overline{%
\kern2\dimen@
\begingroup 
#2%
\endgroup
\kern2\dimen@
}%
\vrule width\dimen@\relax
\mathsurround=1.5\dimen@ 
$%
}%
\ht0=\dimexpr\ht0-\dimen@\relax
\dp0=\dimexpr\dp0+2\dimen@\relax
\vbox{%
\kern\dimen@ 
\copy0 
}%
}

\newcommand{\Ox}{\ensuremath{\mathcal{O}}}

\newcommand{\Q}{\ensuremath{\mathbb{Q}}}

\newcommand{\Z}{\ensuremath{\mathbb{Z}}}
\newcommand{\C}{\ensuremath{\mathbb{C}}}

\newcommand{\OK}{\mathcal{O}_K}
\newcommand{\OL}{\mathcal{O}_L}
\DeclareMathOperator{\Norm}{Norm}

\newcounter{nootje}
\begin{document}

\title{Density of Minimal Integral Mahler Measures in Even Degree Number Fields }

\author{ Bishnu Paudel, Kathleen Petersen and Haiyang Wang}




\begin{abstract}
Let  $M(\Ox_K)$ be the minimal integral Mahler measure of the number field $K$ of discriminant $D_K$.
For every even  $d>2$ we show that assuming the ABC conjecture, there are infinitely many number fields $K$ of degree $d$ such that $\log M(\Ox_K)/\log|D_K|$ realizes a dense subset of the interval $[2/(3d-2), 1/d]$. This density result is the first of its kind, except for a result about quartic fields by the authors.

\end{abstract}

\maketitle

\section{Introduction}

For a number field $K$,  let $D_K$ be the absolute discriminant of $K$ and $\Ox_K$ the ring of integers of $K$. 
Define the minimal  Mahler measure of $\Ox_K$ to be 
$$
M(\OK)
=
\min\{M(\alpha):\alpha\in\OK,\ \Q(\alpha)=K\}.
$$
In this paper, we show that a large range of minimal Mahler measures can be realized for every even degree (greater than 2). 

Bounds for $M(\Ox_K)$ are known to hold in terms of degree and discriminant, where the power of the discriminant is the dominating factor.  For $d=[K:\Q]\geq 2$,
\[
d^{-\frac{d}{2d-2}} |D_K|^{\frac1{2(d-1)}} \leq M(\Ox_K)\leq |D_K|.
\]
This lower bound is due to Mahler in 1964 \cite{MR166188}  and the upper bound follows from Minkowski's convex body theorem (see \cite[Lemma 7.1]{MR4208221}).  Much research has focused upon  sharpening the bounds in terms of the dominant growth factors, the exponents on the discriminant factors depending on properties of $K$. 

In this work, we shed light on  the set of  $M(\Ox_K)$ values  for number fields $K$ of a fixed even degree.  Assuming the ABC conjecture, we prove that  the  $M(\Ox_K)$ values give rise to a dense subset of exponents of $|D_K|$.  This is the first density result of this kind with the exception of results about quartic number fields \cite{zbMATH08231244} by the authors. 
Our main result is the following.
\begin{theorem}\label{thm.main}
Fix $k\geq2$ and put $d=2k$. Let
$$
c\in
\left[\frac1{3k-1},\frac1{2k}\right]
=
\left[\frac{2}{3d-2},\frac1d\right]
$$ be a rational number. Then there exist positive constants $c_1(k)$ and $c_2(k)$ depending only on $k$ such that, assuming the ABC conjecture, there are infinitely many pairwise nonisomorphic fields $K$ defined by degree-$d$ trinomials for which  
\[
c_1(k) |D_K|^c\le M(\OK) \le c_2(k) |D_K|^c.
\]
Moreover, the conclusion holds unconditionally when
$$
c=\frac2{3d-2},\qquad c=\frac4{5d-2},\qquad c=\frac1{d}.
$$
\end{theorem}
We can interpret the exponents in terms of the ratio $\log M(\Ox_K)/\log|D_K|$. Our main result demonstrates that there is a dense subset of cluster points of $\log M(\Ox_K)/\log|D_K|$ in the interval $\left[\frac2{3d-2},\frac1{d}\right]$,   answering a question of Vaaler and Widmer \cite{MR3413883}. 

\subsection{Background} 

Let $f(x)=c \prod_{i=1}^d (x-\alpha_i)\in \C[x]$ be a  non-constant  polynomial. The Mahler measure of  $f$ is 
\[
M(f) = |c| \prod_{ |\alpha_i|\geq 1} |\alpha_i|,
\]
and for an algebraic number $\alpha$, we define $M(\alpha)$ to be the Mahler measure of a minimal polynomial for $\alpha$ over $\Z$ (with content 1).  
The Mahler measure is related to the absolute multiplicative Weil height by $H(\alpha) = M(\alpha)^{\frac1d}$ where $d$ is the degree of  $\alpha$.

A significant amount of research has been centered around  bounds for $M(\Ox_K)$ and 
\[ M(K)= \min\{M(\alpha):\alpha\in K,\ \Q(\alpha)=K\},\] where we have the relationship that $M(K) \leq M(\Ox_K)$. Child and Widmer \cite{MR4742655} improved Mahler's lower bound for totally imaginary fields.   Ruppert  \cite{MR1624340}  established an upper bound  with exponent of  $\tfrac 12$ on the discriminant for totally real number fields of prime degree. Vaaler and Widmer  \cite{MR3074815}  proved this type of upper bound holds when the number field is  not totally imaginary, and  Akhtari, Vaaler and Widmer \cite{AVW1} extended this further. Additionally, they proved a converse statement describing which fields can produce large minimal Mahler measure. 

In terms of $M(K)$,  Silverman  \cite{MR747871}  extended Mahler's  result to  the non-integral setting, proving a lower bound exponent of $\frac1{2(d-1)}$, which equals the integral lower bound exponent established by Mahler.  Vaaler and Widmer  show \cite{MR3074815}  that  the exponent on the upper bound for $M(K)$  is $\tfrac12$ for  totally imaginary number fields,  under the assumption of the truth of the generalized Riemann hypothesis for the Galois closure of the field. This result produces a non-integral small height generator.

There has been additional work showing that certain exponents are realized. 
Ruppert \cite{MR1624340} and Masser \cite{MR1363143} showed that the exponent $\tfrac{1}{2(d-1)}$ on the lower bound is sharp for all degrees by providing non-integral examples. (See also \cite{MR3413883}.) Conversely,  Vaaler and Widmer  \cite{MR3413883} demonstrated that there are families of  fields whose minimal Mahler measure grows faster than this lower bound.  Eldredge and Petersen \cite{MR4468151} showed that different types of cubics achieve the lower bounds above (for integral elements), and also achieve an exponent of $\tfrac13$ on the discriminant for an infinite number of fields. Dubickas \cite{Dubickas} shows that the exponent of $\tfrac1d$ is achieved for infinitely many number fields. 

In \cite{zbMATH08231244} the authors showed that a dense range of exponents is realized for quartic fields. Specifically,   for $c\in [\tfrac16, 1]$ there are absolute constants $c_1,c_2 >0$ such that assuming the ABC conjecture there are infinitely many Galois
quartic fields $K$ for which
\[
c_1 |D_K|^c \le M(\OK) \le c_2  |D_K|^c.
\]
In terms of the language introduced in \cite{MR3413883} this can be expressed by saying that these $c$ values are cluster points for $\log M(\Ox_K)/\log|D_K|$. 
The present work shows that  this type of density result holds for  all fields of even degree (greater than 2).

\section*{AI Declaration}

The authors declare that no artificial intelligence tools were used in the development of the main result of this work. AI-assisted tools were used only for language editing.

\section{Preliminaries}\label{section:preliminaries}

Fix integers $k\geq 2$, $a\geq 0$ and $b\geq 1$  with $\gcd(a,b)=1$ and define the following polynomials in $\Z[z]$:
\begin{align*}
A(z,\lambda)&:=\begin{cases}
3, &\text{if } a=0,\\
3+2\lambda z^a, &\text{otherwise},
\end{cases}\\
B(z)&:= 1+2kz^b,\\
C(z,\lambda)&:=A(z,\lambda)^2B(z)-4.
\end{align*}
Our construction centers around  trinomials of the form 
\[
f_{A,B} (x) := x^{2k}+ABx^k +B,
\]
where the pair of integers $(A,B)$ are specializations of the polynomials $A(z,\lambda)$ and $B(z)$ for well-chosen integer values of $\lambda$ and $z$.  
The relationship between these polynomials and the value $c$ as in Theorem~\ref{thm.main} is the following. For an integer   $k\geq 2$ and $d=2k$, we let $c$ be  a rational number satisfying
$$ c\in\left[\frac1{3k-1},\frac1{2k}\right)=\left[\frac{2}{3d-2},\frac1d\right).$$
We let 
\[ 
\frac{c(3k-1)-1}{1-2kc}=\frac ab\in\Q_{\geq0}, \]
where $a\geq0$ and $b\geq1$ are some fixed integers with
$\gcd(a,b)=1$. (We deal with the $c=\tfrac1d$ case separately.)

The $k$ value governs the degree of our polynomial (and number field), the $a$ and $b$ values determine  $c$,  which corresponds to the exponent on the discriminant in our bounds. The parameter $\lambda$ shifts our $A$ polynomials to ensure that the polynomials are squarefree. We will show in Lemma~\ref{lemma:somelambda} and Lemma~\ref{lem.sep} that  for a fixed $k$ that there are a finite number of $\lambda$ values such that for any $a$ and $b$, at least  one of these $C(z,\lambda)$ polynomials is squarefree (that is, separable).  

\begin{definition}
Given $k\geq 2$, $a\geq 0$ and $b\geq 1$ with $\gcd(a,b)=1$ we  call  a pair of integers $(n, \lambda)$ {\it admissible} if $n,\lambda\geq 1$, $A=A(n,\lambda) \geq 3$,  $B=B(n) \geq 3$, and $C=C(n,\lambda) \geq 1$ are all odd, and $B$ and $C$ are  squarefree and coprime. 
\end{definition}
\noindent
In Lemma~\ref{lem.existence} we will show that given such $k$, $a$, $b$, there is a $\lambda$ for which  there are infinitely many $n$ such that $(n,\lambda)$ is admissible, assuming the ABC conjecture. 
 Our main tool to produce such $A$, $B$,  and $C$ is the following consequence of Granville's work  \cite[Theorem 1]{Granville}; see \cite{MR214556} and  \cite[p. 356]{Poonen} for the unconditional results.

\begin{theorem}\label{lem.squarefree} Let $H\in\Z[z]$ be squarefree over $\Q$. Suppose that no prime square divides $H(n)$ for all integers $n$.
Then, assuming the $ABC$ conjecture, $H(n)$ is squarefree for infinitely many positive integers
$n$. This holds unconditionally when every irreducible factor
of $H$ has degree at most $3$.
\end{theorem}

Given an admissible $(n,\lambda)$ we now construct the fields defined by the trinomials $f_{A,B}$.  When $(n,\lambda)$ is admissible then $B=B(n)$ is squarefree and so with $A=A(n,\lambda)$ the polynomial $f_{A,B}$ is Eisenstein and hence irreducible. In this case, we construct the field 
\[ K= K_{A,B}= \Q[x]/(f_{A,B}(x)) \]
and identify it with $\Q(\theta)$ for some root $\theta$ of $f_{A,B}(x)$.  Therefore, $[K:\Q]=2k=d$.

Set $$\beta=\theta^k.$$
Then $\beta$ is a root of the quadratic
$$
x^2+(AB)x+B=0.
$$
The discriminant of this quadratic polynomial is
$$
\delta=A^2B^2-4B=BC,
$$
since $C$ is defined as $A^2B-4$.  Since $(n,\lambda)$ is admissible, $B$ and $C$ are squarefree and coprime, and so the  integer $\delta$ is squarefree. Moreover, $\delta\equiv1\pmod4$, as $A$ and $B$ are odd, and using the  quadratic formula we can write the root $\beta$ as 
$$
\beta=\frac{1+\sqrt\delta}{2}-\frac{AB+1}{2}
\qquad\text{or}\qquad
\beta=-\frac{1+\sqrt\delta}{2}-\frac{AB-1}{2}.
$$
Define the quadratic number field 
\[
L:=\Q(\beta)=\Q(\sqrt\delta)
\]
so that $[L:\Q]=2$, and   $[K:L]=k$.
It follows that $\Norm_{L/\Q}(\beta)=B$ and   
\[
D_L=\delta,\qquad
\OL=\Z\left[\frac{1+\sqrt\delta}{2}\right]=\Z[\beta].
\]
Further, we let  $\mathfrak D_{K/L}\subseteq\OK$ and
$D_{K/L}\subseteq\OL$ denote the different and the relative
discriminant of $K/L$, respectively.

\subsection{Organization}
In Section~\ref{section:squarefree} we produce admissible pairs. 
In Lemma~\ref{lemma:somelambda} and Lemma~\ref{lem.sep} we will show that for each $k, a$, and $b$ as above there is a $\lambda \leq \lambda_k$ such that $C(z,\lambda)$ is squarefree. The value $\lambda_k$ depends  only on $k$. In Lemma~\ref{lem.existence} we show that  there is a $\lambda\leq \lambda_k$ for which there are infinitely many  integers $n$ such that $(n,\lambda)$ is admissible.  We then consider the fields $K_{A,B}$ corresponding to $A(n, \lambda)$ and $B(n)$ for these admissible values.

In Section~\ref{section:bounds} we  bound $M(\Ox_K)$ in Lemma~\ref{lem.boundOK} and  $|D_K|$ in Lemma~\ref{lem.relative-disc}  depending on $A$, $B$, and $k$. We then use these bounds to prove Theorem~\ref{thm.main}. 
Some of these bounds are phrased in terms of the quantity 
\[
\mathcal B_k:=\max_{0\leq j\leq k}\binom{k}{j} = \binom{k}{\lfloor \tfrac{k}2\rfloor}.
\]
The fact that for a fixed degree  infinitely many fields $K_{A,B}$ are pairwise non-isomorphic  follows from the discriminant bounds in Equation~\eqref{eq.A2} which are a consequence of the bounds in Lemma~\ref{lem.relative-disc}.

\section{Squarefree properties}\label{section:squarefree}

In this section we establish that for each $k\geq 2$, $a\geq 0,$ and $b\geq 1$  there is a $\lambda\geq 1$ for which there are  infinitely many  positive integers $n$ such that the pair $(n,\lambda)$ is admissible, and that the smallest such $\lambda$ is bounded by $k$ alone.  We do so by finding $\lambda$ for which $C(z,\lambda)$ is squarefree. First we show that such a $\lambda$ exists.

\begin{lemma}\label{lemma:somelambda}
For  integers $k\geq 2$, $a\geq 0$ and $b\geq 1$, there is a positive integer  $\lambda$ such that the polynomial $C(z,\lambda)$ is squarefree over $\Q$.
\end{lemma}

\begin{proof}
When $a=0$, for any $\lambda$ we have $C(z,\lambda)=18kz^b+5$, which is clearly a squarefree polynomial over $\Q$. Suppose that $a\geq1$. 
Consider 
$$
C(z,\lambda)=A(z,\lambda)^2B(z)-4\in\Q[z,\lambda],
$$
with $A(z,\lambda)=3+2\lambda z^a$. Then,
$$\frac{\partial C}{\partial\lambda}=4B(z)z^a A (z,\lambda).$$
Since 
$$  C(0,\lambda)=5,\qquad C(z,\lambda)\equiv-4\pmod{A},$$
we have 
$$\gcd( C,z^a)=\gcd(A,C)=1,$$
and hence 
$$
\gcd\left( C,\frac{\partial C}{\partial\lambda}\right)=1 \quad \text{in } \Q[z,\lambda].
$$

We first show that $ C$ is squarefree in the unique factorization domain $\Q[z,\lambda]$. If $p^2\mid C$ for some irreducible $p\in\Q[z,\lambda]$, then we have $ C=p^{2}g$ with $g\in\Q[z,\lambda]$ and 
$$
\frac{\partial C}{\partial\lambda}=p\left(2\,\frac{\partial p}{\partial\lambda}\,g
+p\,\frac{\partial g}{\partial\lambda}\right).
$$
Consequently, $p$ divides 
$$\gcd\left( C,\frac{\partial C}{\partial\lambda}\right)=1,$$
a contradiction. Therefore, $ C$ is squarefree in $\Q[z,\lambda]$.

We now transfer this squarefreeness to $\Q(\lambda)[z]$.  Write
$R=\Q[\lambda]$, a unique factorization domain with fraction field
$F=\Q(\lambda)$, and view $ C(z,\lambda)$ as an element of
$R[z]=\Q[z,\lambda]$. We decompose
$$ C=\operatorname{cont}( C)\cdot C^{*},\qquad  C^{*}\in R[z]\ \text{primitive},
$$
where $\operatorname{cont}( C)\in R$ is the content. Note that every
irreducible factor of $ C$ in $R[z]$ is either an irreducible element of $R$ dividing the content (hence constant in $z$) or a primitive polynomial of positive
$z$-degree. Since $ C$ is squarefree in $R[z]$, Gauss's lemma implies that the primitive irreducible factors of $ C$ in
$R[z]$ remain irreducible and pairwise non-associate in $F[z]$, while the factors in $R$ become units in $F[z]$. Hence
$ C$, regarded as an element of $F[z]=\Q(\lambda)[z]$, is
squarefree.

It follows that,
$$\gcd\left( C,\frac{\partial C}{\partial z}\right)=1 \quad \text{in}\,\ \Q(\lambda)[z].$$
Therefore, the discriminant
$$D(\lambda)=\operatorname{disc}_z  C(z,\lambda)\in\Q[\lambda]$$ is not
identically zero. The leading coefficient of $ C$ with respect to $z$ is
$$(2k)(2\lambda)^2=8k\lambda^2,$$ which is nonzero for $\lambda\neq0$
(and then $\deg_z  C=b+2a$). Hence, for every integer $\lambda$
outside the finite set $$\{0\}\cup\{\lambda:D(\lambda)=0\},$$ the
specialization $C(z)= C(z,\lambda)$ is a squarefree polynomial of degree $b+2a$
over $\Q$.  Fixing such a positive value for $\lambda$ proves the lemma.

\end{proof}

Now we show that for a fixed $k$, $\lambda =1$ suffices for all but perhaps finitely many $a$ and $b$ values. 
\begin{lemma}\label{lem.sep}
Let $k\geq2$ be fixed.  For all but finitely many integers $a\geq0$, and $b\geq1$ with $\gcd(a,b)=1$,  the polynomial $C(z,1)$ is squarefree. 
\end{lemma}

\begin{proof}
It suffices to show that $C=C(z,1)$ is  squarefree modulo some integer for all but finitely many $a$ and $b$ values.  By definition, 
\[ C=A^2B-4 \]
with $A=3+2 z^a$ and $B=1+2kz^b$. It follows that 
\[
C' = A(AB'+2A'B)
\]
where the differentiation is with respect to $z$. With $g=\gcd(C,C')$ in $\Q[z]$ then $g=\gcd(C, C^!)$ where $C^! = AB'+2A'B.$ Note that the leading term of $C$ is $8kz^{2a+b}$ and the constant term is 5.  

First, consider reduction modulo $a>1$ where since $A'$ vanishes we have $C^! = AB'$. The linear combination
\[
ABC^!-B'C = A^2BB'-A^2BB'+4B' = 8kbz^{b-1}.
\]
Therefore, $g\mid 8kbz^{b-1}$. Excluding the cases when $a\mid 5$ and $a \mid 8k$ then the leading term and constant term of $C$ are non-zero modulo $a$ and we conclude that $C$ is squarefree. 

Now consider reduction modulo $b>1$ where since $B'$ vanishes we have $C^!= 2A'B$. The linear combination
\[
A^2C^! - 2A'C   =2A'BA^2-2A^2A'B+8A' = 8A' = 16 a z^{a-1}. 
\]
Excluding the cases when $b\mid 5$ and $b\mid 8k$ then the leading term and constant term of $C$ are non-zero modulo $b$ and we conclude that $C$ is squarefree. 

It follows that for a fixed $k$ there are a finite number of $a$ and $b$ values not shown to be squarefree above. 
\end{proof}

Lemma~\ref{lemma:somelambda} and Lemma~\ref{lem.sep} imply that for a fixed $k$ the minimal $\lambda$ value equals 1 except perhaps for a finite number of $a$ and $b$ values (which depend on $k$). Therefore, for any $a$ and $b$, there is a $\lambda$ value so that $C(z,\lambda)$ is squarefree.  The minimal such $\lambda$ value for a given $a$ and $b$ is bounded above by a function of $k$ alone. We call this bound $\lambda_k$.

We now prove the key ingredient in our construction of the desired fields.

\begin{lemma}\label{lem.existence}
For  integers $k\geq2$, $a\geq0$, and $b\geq1$ with $\gcd(a,b)=1$, there exists $0<\lambda\leq \lambda_k \in\mathbb{Z}$ such that, assuming the ABC conjecture, there are infinitely many $n$ such that $(n,\lambda)$ is admissible.
\end{lemma}

\begin{proof} 
Let $k$, $a$, $b$, and $\lambda$ be as above. 
We consider the polynomials $A(z,\lambda)$, $B(z)$, and $C(z,\lambda)$ defined in Section~\ref{section:preliminaries}. We will show that there is a $\lambda$ such that assuming the ABC conjecture there are infinitely many integral values of $z$ with $(z,\lambda)$ admissible. 

Since $B'(z)=2kbz^{b-1}$, $\gcd(B,B')=1$ in $\Q[z]$ and hence $B$ is squarefree over $\Q$. Also, we observe that 
$$C(z,\lambda)\equiv-4\pmod{B(z)}\quad\text{in }\Z[z].$$
Thus, any $g(z)\in\Q[z]$ dividing both $B(z)$ and $C(z,\lambda)$ must divide $-4$, a nonzero constant; hence $g$ is a unit. Therefore, $B$ and $C$ are coprime in $\Q[z]$.

By the above and Lemma~\ref{lemma:somelambda} and Lemma~\ref{lem.sep}, there is an integer $\lambda_k$ such that there exists a $\lambda\leq \lambda_k$ such that 
$B$ and $C$ are coprime in $\Q[z]$ and squarefree over $\Q$. Therefore, for such a $\lambda$,  the polynomial
$$H(z):=B(z)C(z,\lambda)$$
is squarefree over $\Q$. Moreover,
$$
H(0)=B(0)\,C(0)=1\cdot\bigl(1\cdot 3^{2}-4\bigr)=5,
$$
which is squarefree. In particular, no prime square divides $H(n)$ for all $n$. By Theorem~\ref{lem.squarefree}, assuming the ABC conjecture there are infinitely many positive integers $z$ for which the integers $H(z)=B(z)C(z,\lambda)$ are squarefree. For each such $z$, $B(z)$ {and} $C(z,\lambda)$ are squarefree and coprime as integers. 

It remains to check the arithmetic side conditions. Clearly, $A(z,\lambda)\geq3$ and $B(z)\geq3$ are odd for each positive integer $z$, so $C(z,\lambda)=A(z,\lambda)^2B(z)-4>0$ is odd as well. 
\end{proof}

\begin{remark}\label{remark}
In the proof of Lemma \ref{lem.existence}, if $a=0$ and $b=1$, then $B(z)=1+2kz$ and $C(z,\lambda)=5+18kz$ are both linear. If $a=b=1$, then $B=1+2kz$ is linear, while $C=(1+2kz)(3+2\lambda z)^2-4$ has degree $3$. In either case, every irreducible factor of $H(z)=B(z)C(z)$ has degree at most $3$.  Therefore, in these two cases, Lemma \ref{lem.existence} holds unconditionally by the unconditional clause of Theorem~\ref{lem.squarefree}. 
\end{remark}

\section{Discriminant and Mahler Measure Bounds}\label{section:bounds}

We will use the terminology established in Section~\ref{section:preliminaries}, and assume that $(n,\lambda)$ is admissible for given integers $k$, $a$, $b$, and $\lambda$ as in Lemma~\ref{lem.existence}. We define $A=A(n,\lambda)$, $B=B(n)$ and $C=C(n,\lambda)$ in terms of these values as in Section~\ref{section:preliminaries}. We begin by establishing preliminary bounds for $M(\Ox_K)$.  


\begin{lemma}\label{lem.boundOK}  For a fixed $\lambda$, let $(n,\lambda)$ be admissible and let $K=K_{A,B}$ for $A=A(n,\lambda)$ and $B=B(n)$.  We have
$$
\frac{\sqrt\delta}{2\mathcal B_k}\leq M(\OK)<AB.
$$
\end{lemma}

\begin{proof} We begin by proving the lower bound. Let $\alpha\in\OK$ be such that $K=\Q(\alpha)$.
Since $L\subseteq K$ and $[K:L]=k$, the minimal
polynomial of $\alpha$ over $L$ has degree $k$. Write it as
$$
H_\alpha(X)
=
X^k+c_1X^{k-1}+\cdots+c_k.
$$
Since $\alpha$ is integral over $\Z$, it is integral over
$\OL$, and hence the coefficients of $H_\alpha(X)$ are integral over $\OL$. Since
$\OL$ is integrally closed in $L$, it follows that
$$
c_1,\ldots,c_k\in\OL.
$$
Thus,
$$
H_\alpha(X)\in\OL[X].
$$

If every $c_j$ were rational, then
$$
c_j\in \OL\cap \Q=\Z
$$
for every $j$.  In this case, $H_\alpha(X)\in\Z[X]$.  Since
$H_\alpha(\alpha)=0$, it would follow that $[\Q(\alpha):\Q]\leq k$, contradicting the fact that $[\Q(\alpha):\Q]=[K:\Q]=2k$. Fix an index $j$ for which $c_j\notin\Q$. From Section~\ref{section:preliminaries}, we have
$\OL=\Z[\beta]$, so there are rational integers $u,v$ such that
$$
c_j=u+v\beta.
$$
Since $c_j, \beta\notin\Q$, we must have $v\neq0$. Let
$$
\sigma_1,\sigma_2:L\hookrightarrow\mathbb R
$$
be the two real embeddings. The two conjugates of $\beta$ differ by $\sqrt\delta$, and therefore
\begin{equation}\label{eq.s1-s2}
|\sigma_1(c_j)-\sigma_2(c_j)|=|v|\,|\sigma_1(\beta)-\sigma_2(\beta)|=|v|\sqrt\delta\geq \sqrt\delta .
\end{equation}

For $i=1,2$, apply $\sigma_i$ to the coefficients of
$H_\alpha$, and put
$$
h_i(X)=\sigma_i(H_\alpha)(X),\qquad M_i=M(h_i).
$$
Then, $h_i$ is a monic polynomial of degree $k$, and its roots are the
images of $\alpha$ under the $k$ embeddings of $K$ extending
$\sigma_i$.  If these roots are $\rho_{i,1},\ldots,\rho_{i,k}$,
then
$$
M_i=\prod_{\ell=1}^k \max\{1,|\rho_{i,\ell}|\}.
$$
Since the coefficient $\sigma_i(c_j)$ is, up to sign, the $j$-th
elementary symmetric function of the roots $\rho_{i,1},\ldots,\rho_{i,k}$, we have the following, using the triangle inequality and the binomial theorem
$$
|\sigma_i(c_j)|\leq\sum_{1\leq \ell_1<\cdots<\ell_j\leq k}|\rho_{i,\ell_1}\cdots\rho_{i,\ell_j}|\leq\binom{k}{j} M_i\leq\mathcal B_k M_i .
$$
Combining this with \eqref{eq.s1-s2}, we get
\begin{equation}\label{eq.d}
\sqrt\delta\leq|\sigma_1(c_j)-\sigma_2(c_j)|\leq|\sigma_1(c_j)|+|\sigma_2(c_j)|\leq\mathcal B_k(M_1+M_2).
\end{equation}
Finally, the roots of $h_1$ and $h_2$, taken together, are exactly
the $2k$ conjugates of $\alpha$ over $\Q$.  Since both $h_1$ and
$h_2$ are monic, the Mahler measure factors as
$$
M(\alpha)=M_1M_2,$$ and because $M_i\geq 1$ for $i=1,2$ it follows that 
\begin{equation}\label{eq.M1+M2}
M_1+M_2\leq 2M_1M_2=2M(\alpha).
\end{equation}
From \eqref{eq.d} and \eqref{eq.M1+M2}, we conclude that 
$$\frac{\sqrt\delta}{2\mathcal B_k}\leq M(\alpha),
$$
which establishes the lower bound. 

To prove the upper bound, $M(\Ox_K)< AB$, since $\theta \in \Ox_K$ it suffices to show that $M(\theta)< AB$. Recall that
\[ x^{2}+ABx+B\]  
is a minimal polynomial of $\beta = \theta^k$ over $\Z$.  Let $\beta_1$ and $\beta_2$ be the roots of this quadratic, so $\beta=\beta_i$ for $i=1$ or $2$. Since $\delta=A^2B^2-4B$, we can take
$$
|\beta_1|=\frac{AB+\sqrt\delta}{2}<AB,
\qquad
|\beta_2|=\frac{AB-\sqrt\delta}{2},
\qquad |\beta_1||\beta_2|=B.
$$
 Since $A\geq3$, we get $|\beta_1|>B$ and hence $|\beta_2|<1$. Note that for each $i=1,\,2$, the $k$ roots of $x^k-\beta_i$ all have
modulus $|\beta_i|^{1/k}$. These $2k$ roots together are precisely the conjugates of $\theta$. Therefore,
$$M(\theta)=\prod_{j=1}^k|\beta_1|^{1/k}=|\beta_1|.$$
This completes the proof.
\end{proof}

We now establish bounds for the discriminant $D_K$. 
\begin{lemma}\label{lem.relative-disc} Let $(n,\lambda)$ be admissible and let $K=K_{A,B}$ for $A=A(n,\lambda)$ and $B=B(n)$.  We have
\begin{equation*}
\delta^kB^{k-1}
\leq |D_K|
\leq k^{2k}\delta^kB^{k-1}.
\end{equation*}
\end{lemma}

\begin{proof}
Let $\mathfrak D_{K/L}\subseteq\OK$ and
$D_{K/L}\subseteq\OL$ denote the different and the relative
discriminant of $K/L$, respectively.  By the relative discriminant identity \cite[Ch.~III, Cor.~2.10]{Neukirch}, we have
$$
|D_K|=|D_L|^k\Norm_{L/\Q}(D_{K/L})
=\delta^k\Norm_{L/\Q}(D_{K/L}),
$$
where the last equality follows from the fact that $\delta = D_L$ (see Section~\ref{section:preliminaries}). Therefore, it suffices to show that 
\begin{equation}\label{eq.relative-disc}
B^{k-1}\leq\Norm_{L/\Q}(D_{K/L})\leq k^{2k}B^{k-1}.
\end{equation}

Since $\theta^k=\beta$ and $[K:L]=k$, the minimal polynomial of $\theta$ over $L$ is
\begin{equation*}\label{eq.minbeta}
X^k-\beta.
\end{equation*}
Consequently, $1,\theta,\ldots,\theta^{k-1}$ is an $L$-basis of $K$. Since it is a power basis, its discriminant equals that of $X^k-\beta$ (see \cite[Example 1.3.7]{Prasolov}):
$$
\operatorname{disc}(1,\theta,\ldots,\theta^{k-1})
=
(-1)^{(k-1)(k-2)/2}k^k\beta^{k-1}.
$$
Since $\theta\in\OK$, all elements of this $L$-basis lie in $\OK$, so
 $$\operatorname{disc}(1,\theta,\ldots,\theta^{k-1})\in D_{K/L}.$$
 Hence $D_{K/L}$ divides the principal
ideal $(k^k\beta^{k-1})\Ox_L$. Therefore, taking absolute norms from $L$ to $\Q$ gives
$$
\Norm_{L/\Q}(D_{K/L})
\leq
\left|\Norm_{L/\Q}
\left(k^k\beta^{k-1}\right)\right|.
$$
Because $[L:\Q]=2$ and
$\left|\Norm_{L/\Q}(\beta)\right|=B$, we obtain
$$
\Norm_{L/\Q}(D_{K/L})
\leq
k^{2k}B^{k-1}.
$$
This establishes the upper bound in \eqref{eq.relative-disc}.

For the reverse inequality, $B^{k-1}\leq\Norm_{L/\Q}(D_{K/L})$,  write the prime-ideal factorization of $(\beta)=\beta \Ox_L$ as
$$
(\beta)=\prod_{\mathfrak q}\mathfrak q^{a_{\mathfrak q}}.
$$
Taking the ideal norm and using 
$\Norm_{L/\Q}((\beta))=\left|\Norm_{L/\Q}(\beta)\right|=B$  yields
$$
B
=
\prod_{\mathfrak q}
\Norm_{L/\Q}(\mathfrak q)^{a_{\mathfrak q}}.
$$
Consequently, every prime ideal dividing $(\beta)$ lies above a rational
prime dividing $B$, and every rational prime dividing $B$ has at least
one prime ideal above it dividing $(\beta)$. Since each rational prime $q$ dividing $B$ divides $D_L$, such a prime $q$ ramifies in the quadratic extension $L/\Q$. Thus
there is a unique prime ideal $\mathfrak q$ of $\OL$ above $q$,
and
$$
q\OL=\mathfrak q^2,
\qquad
\Norm_{L/\Q}(\mathfrak q)=q.
$$ Since
$B$ is squarefree, $q$ occurs with exponent exactly $1$ in
$\Norm_{L/\Q}((\beta))=B$. It follows that
$$
a_{\mathfrak q}=1,
$$
and hence
$$
(\beta)=\prod_{q\mid B}\mathfrak q.
$$

Fix a prime $q\mid B$ and let
$\mathfrak q$ be the unique prime ideal in  $\OL$ above $q$.

\begin{claim} 
The ideal  $\mathfrak q$  is totally
ramified in $K/L$, that is, $$\mathfrak q\OK=\mathfrak Q^k$$ for a single
prime $\mathfrak Q$ of $\OK$.
\end{claim}

We now prove the claim. Let $\mathfrak Q$ be
any prime of $\OK$ above $\mathfrak q$, with ramification index $e(\mathfrak Q/\mathfrak q)$ and
inertia degree $f(\mathfrak Q/\mathfrak q)$.
Let $v_{\mathfrak q}$ and $v_{\mathfrak Q}$ denote the normalized
valuations on $L$ and $K$ associated with $\mathfrak q$ and
$\mathfrak Q$, respectively. Since $\theta^k=\beta$ and
$v_{\mathfrak q}(\beta)=1$, we have
\begin{equation*}
k\,v_{\mathfrak Q}(\theta)
=v_{\mathfrak Q}(\beta)
=e(\mathfrak Q/\mathfrak q)\,v_{\mathfrak q}(\beta)
=e(\mathfrak Q/\mathfrak q).
\end{equation*}
Thus $k\mid e(\mathfrak Q/\mathfrak q)$. On the other hand, the fundamental identity
\cite[Ch.~I, Prop.~8.2]{Neukirch} gives
\begin{equation*}
\sum_{\mathfrak Q\mid\mathfrak q}
e(\mathfrak Q/\mathfrak q)f(\mathfrak Q/\mathfrak q)
=[K:L]=k.
\end{equation*}
Every summand is therefore a positive multiple of $k$. Since their sum is
$k$, there can be only one prime $\mathfrak Q$ above $\mathfrak q$, and for
this prime
\begin{equation*}
e(\mathfrak Q/\mathfrak q)=k,
\qquad
f(\mathfrak Q/\mathfrak q)=1.
\end{equation*}
Consequently,
$$
\mathfrak q\OK=\mathfrak Q^k.$$
This proves the claim.

By \cite[Ch.~III, Thm.~2.6]{Neukirch}, we have
\begin{equation*}
	v_{\mathfrak Q}(\mathfrak D_{K/L})\geq e(\mathfrak Q/\mathfrak q)-1=k-1.
\end{equation*}
Since distinct primes $q\mid B$ give distinct primes $\mathfrak Q$, it follows that
$$
\prod_{q\mid B}\mathfrak Q^{\,k-1}
\mid
\mathfrak D_{K/L}.
$$
Applying
$\Norm_{K/L}$ and using $\Norm_{K/L}(\mathfrak D_{K/L})=D_{K/L}$ \cite[Ch.~III, Thm.~2.9]{Neukirch} and
$\Norm_{K/L}(\mathfrak Q)=\mathfrak q^{\,f(\mathfrak Q/\mathfrak q)}$ with $f(\mathfrak Q/\mathfrak q)=1$ gives
$$
\prod_{q\mid B}\mathfrak q^{\,k-1}
\Bigm|
D_{K/L},
$$
as ideals of $\OL$.
Finally, taking $\Norm_{L/\Q}$, using
$\Norm_{L/\Q}(\mathfrak q)=q$, we obtain
$$
\Norm_{L/\Q}(D_{K/L})\geq\prod_{q\mid B}\Norm_{L/\Q}(\mathfrak q)^{\,k-1}=\Bigl(\prod_{q\mid B}q\Bigr)^{k-1}=B^{k-1},$$
where we have used the fact that $B$ is squarefree to establish the last equality.
This establishes the lower bound in \eqref{eq.relative-disc} and completes the proof.
\end{proof}

\subsection{Proof of Theorem~\ref{thm.main}}

First, we consider the case when $c=\tfrac1d=\tfrac1{2k}$, as we will exclude this endpoint from our general proof of Theorem~\ref{thm.main}.

\begin{prop}\label{prop.upper}
Fix $k\geq2$ and an odd prime $\ell$. There are infinitely many odd $A\geq3$ for which
$A^2\ell-4$
is squarefree. Moreover, there exist positive constants $c_1(k)$ and $c_2(k)$ such that the fields $K$ defined by the polynomials $f_{A,B}$ with $B=\ell$ satisfy
$$
c_1(k)|D_K|^{\frac1{2k}}\leq M(\OK)\leq c_2(k)|D_K|^{\frac1{2k}}.
$$ 
\end{prop}
\begin{proof}
Define $$G(z):=\ell (2z+1)^2-4=4\ell z^2+4\ell z+\ell-4\in\Z[z],$$
which is a quadratic with discriminant $64\ell\neq0$. Hence, $G$ is squarefree as a polynomial over $\Q$.
We now show  that no prime square divides $G(n)$ for all integers $n$. Suppose, to the contrary, that 
\[ p^2\mid G(n)\]
 for all $n\in\Z$. Then,
$$p^2\mid G(1)-G(0)=8\ell.$$
This implies that either $p=2$ or $p=\ell$. Since $G(n)=\ell(2n+1)^2-4$ is odd, we cannot have $p=2$. Also, $G(n)\equiv-4\pmod\ell$, so $\ell\nmid G(n)$, contradicting  our assumption that $p^2=\ell^2 \mid G(n)$.

By Estermann's squarefree-values theorem for quadratic polynomials
\cite{Estermann}, since no prime square divides $G(n)$ for all integers $n$,  there are infinitely many positive integers $n$ for
which $G(n)$ is squarefree.  For these $n$, the integers
$$
A:=2n+1\geq3
$$
are odd, and
$$
A^2 \ell-4=G(n)
$$
are squarefree. Take $B=\ell$.  Then $B\geq3$ is odd and squarefree, while $C=A^2 \ell-4$ is odd, squarefree, and coprime to $B$. Thus, the above construction yields infinitely many integer pairs $(A,B)$ satisfying all the required properties in Lemma \ref{lem.existence} unconditionally.

Now, consider the fields $K=K_{A,B}$ given by the polynomials $f_{A,B}(x)$. Then, since $B=\ell$ is fixed, it follows from
Lemma~\ref{lem.boundOK}  and Lemma~\ref{lem.relative-disc} that since $\delta =BC=\ell(A^2\ell-4)$, 
$$a_1A\leq M(\mathcal O_K)\leq a_2A \quad \text{and}\quad b_1A^{2k}\leq |D_K|\leq b_2A^{2k},$$
for some positive constants $a_1$, $a_2$, $b_1$, and $b_2$, depending only on $k$. Hence, combining these two inequalities, we get 
$$a_1\left(\frac{|D_K|}{b_2}\right)^\frac{1}{2k}\leq M(\mathcal O_K)\leq a_2\left(\frac{|D_K|}{b_1}\right)^\frac{1}{2k}.$$
This completes the proof.
\end{proof}


Now we prove our main theorem. 

\begin{proof}[Proof of Theorem \ref{thm.main}]
Let $k\geq 2$ and $c\in [1/(3k-1), 1/2k)$ be given, and $a$, $b$ as in Section~\ref{section:preliminaries}.  Then by Lemma~\ref{lem.existence} there is a $\lambda\leq \lambda_k$ such that assuming the ABC conjecture there are infinitely many $n$ such that $(n,\lambda)$ is admissible. Let $A=A(n,\lambda)$, $B=B(n)$ and $C=C(n,\lambda)$ for some such $n$ and $\lambda$.

Recall that $\delta=A^2B^2-4B$. Since $A\geq3$ and $B\geq3$, we have
$$\tfrac14 A^2B^2 \leq\delta\leq A^2B^2,
$$ 
and hence, from Lemma \ref{lem.boundOK},
\begin{equation}\label{eq.A1}
\frac{AB}{4\mathcal B_k}\leq M(\OK)<AB,\end{equation}
and, from Lemma \ref{lem.relative-disc},
\begin{equation}\label{eq.A2}
\tfrac{1}{4^k}B^{3k-1}A^{2k}\leq |D_K|\leq {k^{2k}}B^{3k-1}A^{2k}.
\end{equation}
From the definition of $A$ and $B$ (see Section~\ref{section:preliminaries}),   if $N>2$  and since $\lambda \geq 1$ there exist positive constants $\mu_1$, $\mu_2$, $\nu_1$ and $\nu_2$ such that 
$$\mu_1N^b\leq B\leq \mu_2N^b \quad \text{and}\quad \nu_1N^a\leq A\leq \nu_2N^a.$$
We can take $\mu_1=2k$, $\mu_2=3k$, $\nu_1=2\lambda$, and $\nu_2 = 3\lambda$, so in particular each is at least 1.

Now, it follows from \eqref{eq.A1} and \eqref{eq.A2} that there are positive constants $\mu_3$, $\mu_4$, $\nu_3$, and $\nu_4$ 
satisfying 
\begin{align*}
\mu_3N^{a+b}\leq M(\OK)<\mu_4N^{a+b}\quad \text{and}\quad
\nu_3N^{2ak+b(3k-1)}\leq |D_K|\leq \nu_4N^{2ak+b(3k-1)}.
\end{align*}
We can take $\mu_3  = \mu_1\nu_1/4\mathcal{B}_k$, $\mu_4  = \mu_2\nu_2=9k\lambda$, $\nu_3  = \mu_1^{3k-1}\nu_1^{2k}/4^k$, and $\nu_4  = k^{2k}\mu_2^{3k-1}\nu_2^{2k}$.
Solving for $c$ in the defining equation for $\tfrac{a}{b}$, we get 
$$c=\frac{a+b}{2ak+b(3k-1)}.$$
Therefore, combining the last two inequalities yields
$$\mu_3\left(\frac{|D_K|}{\nu_4}\right)^c\leq M(\mathcal O_K)\leq \mu_4\left(\frac{|D_K|}{\nu_3}\right)^c.$$
 
The constant on the lower bound is 
\[
\frac{\mu_3}{\nu_4^c} = \frac{\mu_1\nu_1}{4\mathcal{B}_kk^{2kc}\mu_2^{(3k-1)c}\nu_2^{2kc}}  \geq  \frac{\mu_1\nu_1}{4\mathcal{B}_kk\mu_2^{\frac{3k-1}{2k}}\nu_2} 
\geq \frac{1}{3\mathcal{B}_k (3k)^{\frac{3k-1}{2k}}}=:c_1(k).
\]
where we have used the fact that $k, \lambda\geq 1$ and $c\leq \tfrac1{2k}$.

The constant on the upper bound is 
\[ \frac{ \mu_4}{ \nu_3^c} =  \frac{ 4^{kc}\mu_2\nu_2}{\mu_1^{c(3k-1)}\nu_1^{2kc}} \leq  \frac{ 2 \mu_2\nu_2}{\mu_1 \nu_1^{\frac{2k}{3k-1}}} \leq 9\lambda^{\frac13} \leq 9\lambda_k^{\frac13}=:c_2(k).
\]
where we have used the fact that $\tfrac{1}{3k-1}\leq c\leq \tfrac1{2k}$ and $\lambda \leq \lambda_k$.
This  establishes Theorem~\ref{thm.main}.

\emph{Unconditional exponents:}
Note that our proof depends on the $ABC$ conjecture only through Lemma \ref{lem.existence}. As noted in Remark \ref{remark}, that lemma holds unconditionally in the cases $(a,b)=(0,1)$ and $(a,b)=(1,1)$. These correspond, respectively, to
$$
c=\frac1{3k-1}=\frac2{3d-2}
\quad \text{and}\quad
c=\frac2{5k-1}=\frac4{5d-2},
$$
and $$c=\frac{1}{2k}=\frac1d$$
follows from Proposition \ref{prop.upper}.

Finally, it follows from \eqref{eq.A2} that the field discriminants tend to infinity, so a subsequence consists of pairwise nonisomorphic fields. This completes the proof.
\end{proof}

\bibliographystyle{amsplain}
\bibliography{Trinomial.bib}

\noindent\rule{4cm}{.5pt}
\vspace{.25cm}

\noindent {\small Bishnu Paudel}\\
{\small Department of Mathematics and Statistics, University of Minnesota Duluth, Duluth MN 55812} \\
{\small email: {\tt bpaudel@umn.edu }}

\vspace{.25cm}

\noindent {\small Kathleen Petersen}\\
{\small Department of Mathematics and Statistics, University of Minnesota Duluth, Duluth MN 55812} \\
{\small email: {\tt kpete@umn.edu}}

\vspace{.25cm}

\noindent {\small Haiyang  Wang}\\
{\small Department of Mathematics and Statistics, University of Minnesota Duluth, Duluth MN 55812} \\
{\small email: {\tt wan02600@umn.edu}}
\end{document}